\documentclass[11pt]{amsart}
\usepackage{geometry}
\usepackage{amsmath, amssymb, amsthm}
\usepackage{hyperref}
\usepackage{booktabs}
\usepackage{cleveref}
\usepackage{tikz}
\usetikzlibrary{decorations.pathreplacing}
\usepackage{xcolor}
\usepackage{tcolorbox}
\usepackage{diagbox}
\usepackage{inconsolata}
\usepackage{placeins}

\tcbuselibrary{skins, breakable}

\makeatletter
\newcommand{\printamssignature}{%
  \enddoc@text
  \global\let\enddoc@text\@empty % prevent automatic repetition at \end{document}
}
\makeatother

\newtheorem{theorem}{Theorem}[section]
\newtheorem{lemma}[theorem]{Lemma}
\newtheorem{corollary}[theorem]{Corollary}

\theoremstyle{definition}
\newtheorem{definition}[theorem]{Definition}

\newcommand{\abs}[1]{\left| #1 \right|}
\newcommand{\M}{\mathcal{M}}
\newcommand{\Mlab}[2]{\M^{\mathrm{lab}}_{#1,#2}}
\newcommand{\Mcan}[2]{\M^{\mathrm{can}}_{#1,#2}}
\newcommand{\basischar}{\text{\ttfamily *}}
\newcommand{\nonbasischar}{\text{\ttfamily 0}}

\title{Generation of Matroids with Ten Elements}
\author{Giorgos Mousa}
\address{University of Electronic Science and Technology of China}
\email{gmousa@proton.me}
\date{\today}


\begin{document}

\begin{abstract}
We complete the generation of all non-isomorphic matroids with $10$ elements.
Let $\M_{r, n}$ denote the number of non-isomorphic matroids of rank $r$ over a
ground set of $n$ elements. In particular, we determine the previously unknown
values of $\M_{5, 10}$ and $\M_{3, 13}$, and we generate the corresponding
matroids.

In order to achieve this, we implement the orderly algorithm described in
\cite{MMIB12}, with extended pruning of the search space, and a DFS search over
partial permutations for the expensive canonicity check. The implementation is
made publicly available~\cite{Mou26}.

We also design a fast procedure for the determination of some standard matroid
properties, for which we provide the enumeration results.
\end{abstract}

\maketitle

\vspace{-0.1cm}
% ---------------------------------------------------------------
\section{Introduction}
% ---------------------------------------------------------------

Matroids are an object of extensive research in areas such as combinatorics,
algebra, geometry, and computer science.
The generation of non-isomorphic matroids is very useful for experimenting with
and understanding the properties of matroids. It is a challenging computational
task, as the number of matroids in general scales exponentially both in terms of
the rank and number of elements.
The main previous works on this subject are all more than 15 years old, starting
from the generation of all $8$-element matroids~\cite{BCH73}, to all $9$-element
matroids~\cite{MR08}, and then to $10$-element matroids of most ranks except
for the very large rank-$5$ case~\cite{MMIB12}. In this work, we conclude the
generation of all $10$-element matroids.

In \Cref{tab:matroid}, we present the known values of $\M_{r, n}$, i.e., the
number of non-isomorphic matroids of rank $r$ on $n$ elements.

\begin{table}[htbp]
\centering
\ttfamily
\small
\begin{tabular}{rrrrrrrrrrrrrrr}
\toprule
\diagbox[width=2em]{r}{n} & 0 & 1 & 2 & 3 & 4 & 5 & 6 & 7 & 8 & 9 &         10 &     11 &       12 &                  13 \\
\midrule
0  & 1 & 1 & 1 & 1 & 1 &  1 &  1 &   1 &   1 &      1 &                      1 &      1 &        1 &                   1 \\
1  &   & 1 & 2 & 3 & 4 &  5 &  6 &   7 &   8 &      9 &                     10 &     11 &       12 &                  13 \\
2  &   &   & 1 & 3 & 7 & 13 & 23 &  37 &  58 &     87 &                    128 &    183 &      259 &                 359 \\
3  &   &   &   & 1 & 4 & 13 & 38 & 108 & 325 &   1275 &                  10037 & 298491 & 31899134 & \textbf{9156392629} \\
4  &   &   &   &   & 1 &  5 & 23 & 108 & 940 & 190214 &             4886380924 &     -- &       -- &                  -- \\
5  &   &   &   &   &   &  1 &  6 &  37 & 325 & 190214 & \textbf{3222227959444} &     -- &       -- &                  -- \\
6  &   &   &   &   &   &    &  1 &   7 &  58 &   1275 &             4886380924 &     -- &       -- &                  -- \\
7  &   &   &   &   &   &    &    &   1 &   8 &     87 &                  10037 &     -- &       -- &                  -- \\
8  &   &   &   &   &   &    &    &     &   1 &      9 &                    128 & 298491 &       -- &                  -- \\
9  &   &   &   &   &   &    &    &     &     &      1 &                     10 &    183 & 31899134 &                  -- \\
10 &   &   &   &   &   &    &    &     &     &        &                      1 &     11 &      259 & \textbf{9156392629} \\
11 &   &   &   &   &   &    &    &     &     &        &                        &      1 &       12 &                 359 \\
12 &   &   &   &   &   &    &    &     &     &        &                        &        &        1 &                  13 \\
13 &   &   &   &   &   &    &    &     &     &        &                        &        &          &                   1 \\
\bottomrule
\end{tabular}
\caption{Known values of $\M_{r, n}$. Bold indicates the new results.}
\label{tab:matroid}
\end{table}

Some closed forms relevant to \Cref{tab:matroid}:
\begin{itemize}
    \item $\M_{r, n} = \M_{n - r, n}$ (matroid duality).
    \item $\M_{0, n} = \abs{\{\text{matroid with } n \text{ loops}\}}= 1$.
    \item $\M_{1, n} = \sum_{i=1}^{n}\abs{\{\text{matroid with } i \text{ non-loops}\}} = n$.
    \item $\M_{2, n} = \sum_{i=2}^{n}(P(i) - 1)$, where $P(i)$ counts the
          positive integer partitions of $i$.
\end{itemize}

\smallskip

The main results of this work are the following enumeration theorems, together
with the generation of the corresponding matroids.

\begin{theorem}
\label{thm:main}
The number of non-isomorphic matroids on $10$ elements is $3{,}232{,}000{,}741{,}644$.
This is determined following the computation of
$\M_{5, 10} = 3{,}222{,}227{,}959{,}444$.
\end{theorem}

\begin{theorem}
\label{thm:rank-3}
There are $\M_{3, 13} = 9{,}156{,}392{,}629$ non-isomorphic matroids of rank $3$
on $13$ elements.
\end{theorem}

As mentioned, the most extensive previous computational results were obtained
by~\cite{MMIB12} for all $0 \le r \le n \le 10$, except for the case where $r =
5$ and $n = 10$. They also computed all rank-$3$ matroids for $n \le 12$.

Our algorithm verifies and extends these results by building upon the algorithm
described in~\cite{MMIB12}. We introduce some improvements which result in a
significant speedup and which enable us to generate further values \footnote{The
time required to verify all previous results is less than 2 core-days on
a modern computer. Contrasting with the 79 days cited in~\cite{MMIB12}, we
estimate that this $\mathord{\sim}\,40\times$ speedup is to be attributed
to hardware improvements in the intervening time ($\mathord{\sim}\,4\times$)
and our algorithmic/implementation improvements ($\mathord{\sim}\,10\times$).
The $\M_{3, 13}$ result also requires less than a day to compute. The result
for $\M_{5, 10}$ requires a more significant amount of time, for which we
employed parallel processing in order to complete in $25$ days (completed in
May 2026). The cumulative time required was about 6,000 core-days.}. We also
develop a simple custom compression scheme, which, together with the widely
used XZ compression utility, allows us to store all matroids in an efficiently
decompressible format in less than $430\,\mathrm{GiB}$. The description of our
implementation appears in \Cref{sec:algorithm}.

% ---------------------------------------------------------------
\section{Preliminaries}
\label{sec:preliminaries}
% ---------------------------------------------------------------

Matroids are a generalization of the notion of linear independence. We
use~\cite{Oxl06} as a reference for the following definitions.

\begin{definition}
A \emph{matroid} $M = (E, \mathcal{I})$ consists of a finite ground set $E$,
and a collection of sets $\mathcal{I} \subseteq 2^E$, called independent sets,
that satisfies the following axioms:
\begin{itemize}
    \item $\emptyset \in \mathcal{I}$; \hfill (nonempty)
    \item if $J \in \mathcal{I}$ and $I \subset J$, then $I \in \mathcal{I}$;
          \hfill (downwards closed)
    \item if $I, J \in \mathcal{I}$ and $\abs{I} < \abs{J}$, then $\exists e
          \in J \setminus I : I \cup \{e\} \in \mathcal{I}$. \hfill
          (augmentation axiom)
\end{itemize}

A \emph{basis} of $M$ is a maximal independent set. All bases have the same
cardinality, called the \emph{rank} of $M$, denoted $r(M)$. More generally, the
\emph{rank function} $r : 2^E \to \mathbb{Z}_{\geq 0}$ is defined by
$r(A) = \max\{\abs{I} : I \in \mathcal{I}, I \subseteq A\}$ for $A \subseteq
E$. A \emph{circuit} is a minimal dependent set. A \emph{flat} (or
\emph{closed set}) is a set $F \subseteq E$ such that $r(F \cup \{e\}) > r(F)$
for all $e \in E \setminus F$, i.e., adding any element strictly increases the
rank. A \emph{hyperplane} is a flat of rank $r(M)-1$.
\end{definition}

The following, more specialized definitions, are very useful for the purpose
of generating single-element matroid extensions. They were first introduced
by~\cite{Cra64}.
\begin{definition}
A \emph{modular cut} of a matroid is a collection $\mathcal{M}$ of flats such
that:
\begin{itemize}
    \item if $F \in \mathcal{M}$ and $F \subseteq F'$ for some flat $F'$, then
          $F' \in \mathcal{M}$; \hfill (upwards closed)
    \item if $F_1, F_2 \in \mathcal{M}$ are a modular pair, i.e.,
          $r(F_1) + r(F_2) = r(F_1 \cap F_2) + r(F_1 \cup F_2)$, then
          $F_1 \cap F_2 \in \mathcal{M}$. \hfill (modular closure)
\end{itemize}
\end{definition}
\begin{definition}
A \emph{linear subclass} of a matroid $M$ is a subset $\mathcal{L}$ of its
hyperplanes such that:
\begin{itemize}
    \item if $H_1, H_2 \in \mathcal{L}$ satisfy $r(H_1 \cap H_2) = r(M) - 2$,
    and $H_3$ is a hyperplane for which $H_1 \cap H_2 \subset H_3$, then $H_3
    \in \mathcal{L}$.
\end{itemize}
\end{definition}
The empty modular cut corresponds to the coloop extension of $M$. Nonempty
modular cuts are in bijection with linear subclasses: the linear subclass
$\mathcal{L}$ corresponding to a nonempty modular cut $\mathcal{M}$ consists
of the hyperplanes of $M$ that belong to $\mathcal{M}$. Both structures
equivalently characterize the non-coloop single-element extensions of $M$.
Given $\mathcal{L}$, the corresponding extension on $E \cup \{e\}$ has as bases
the independent $(r(M) - 1)$-sets that are not a subset of a hyperplane in
$\mathcal{L}$, each extended by $e$, and the original bases of $M$.

% ---------------------------------------------------------------
\section{Algorithm}
\label{sec:algorithm}
% ---------------------------------------------------------------

The main idea behind the algorithm is one of inductive generation based
on single-element extensions of already generated matroids. The naive
implementation of this algorithm would produce many isomorphic matroids
for which it would be very costly to clear through isomorphism checking. In
order to avoid these isomorphism checks, \cite{MMIB12} proposed the use of
an \emph{orderly} algorithm, one that defines a canonical representation of
a matroid which is easier to check when producing a candidate matroid. In
other words, they pick a canonical representative from the isomorphism class
of a matroid, and discard any generated noncanonical matroids. The canonical
representative is chosen in a way which assures its generation from a smaller
canonical matroid. Our enumeration is based on~\cite{MMIB12} with the following
improvements:

\begin{enumerate}
    \item DFS search over inverse partial permutations with early pruning for
        the canonicity check (the most expensive subroutine).
    \item Conditional pruning of the hyperplane inclusion branch of the DFS that
        produces linear subclasses (matroid extensions).
\end{enumerate}

\begin{tcolorbox}[
  enhanced,
  title={Algorithm output format},
  fonttitle=\bfseries\small,
  colback=white,
  colframe=black!30,
  colbacktitle=black!8,
  coltitle=black,
  boxrule=0.5pt,
  arc=4pt,
  left=10pt, right=10pt, top=8pt, bottom=8pt,
]
  \begin{minipage}[t]{0.52\linewidth}
    \small\textbf{\textcolor{gray}{DESCRIPTION}}\\[6pt]
    The algorithm outputs strings of length $\binom{n}{r}$ over the
    alphabet $\{\basischar,\, \nonbasischar\}$. The choice of these symbols
    follows \cite{MMIB12}.\\[8pt]
    Each line of the output corresponds to a matroid, encoded as follows:
    Each character signifies whether an $r$-set is a basis ($\basischar$) or a
    nonbasis ($\nonbasischar$).\\[8pt]
    The order of the $r$-sets is lexicographic on their reverse sorting. E.g.,
    $\{1, 2, 3\} < \{0, 1, 4\}$, because $(3, 2, 1) < (4, 1, 0)$.
    This is also known as the \emph{colex} order.\\[8pt]
    Assuming $\basischar < \nonbasischar$, the canonical representative
    of an isomorphism class is its lexicographically \emph{largest} colex
    string.\\[8pt]
    In contrast, the output strings are given in lexicographic order.
    In fact, they are produced in such order given the nature of the
    algorithm's DFS traversal over linear subclasses (more details in
    \Cref{sec:linear-subclasses}).
  \end{minipage}%
  \hfill
  \begin{minipage}[t]{0.44\linewidth}
    \small\textbf{\textcolor{gray}{EXAMPLE}}\\[6pt]
     For $(r=2, n=5)$, the algorithm produces strings of length $\binom{5}{2} =
     10$ and 13 output lines, corresponding to all (canonical) non-isomorphic
     $(2, 5)$-matroids.
    \begin{tcolorbox}[
      enhanced,
      colback=black!4,
      colframe=black!20,
      boxrule=0.4pt,
      arc=3pt,
      left=6pt, right=6pt, top=5pt, bottom=5pt,
    ]
      \ttfamily\footnotesize
      \textcolor{gray}{\$ ./build/IC 2 5}\\
      **********\\
      0*********\\
      0****0****\\
      00*0**0***\\
      000*******\\
      000******0\\
      0000**0***\\
      0000**0**0\\
      00000*00**\\
      000000****\\
      0000000***\\
      00000000**\\
      000000000*
    \end{tcolorbox}
    \small The (colex) order of the 2-sets is $01~02~12~03~13~23~04~14~24~34$.
  \end{minipage}
\end{tcolorbox}

\subsection{Canonicity check - DFS over partial inverse permutations}

The canonicity check strongly dominates as the most time-consuming aspect of the
algorithm ($>98\%$ for $r=5$, $n=10$). In~\cite{MMIB12}, the canonicity check
is described as ``straightforward orbit traversal''. Their implementation was
not available to us, and an orbit traversal implementation we tested was less
efficient than the partial-permutation DFS described below.

Each permutation acts on the colex string being tested (the base colex). Instead
of linearly traversing permutations one-by-one, and testing the permuted colex
against the base colex, we iteratively build partial inverse permutations and
check the partial permuted colex that they determine. We start by determining
the first $r$ positions of an inverse permutation. If $k$ are the currently
determined positions, the addition of a new element determines the next
$\binom{k+1}{r} - \binom{k}{r}$ positions. At each DFS node, we test such a
block of newly determined positions, and, if they agree with the base colex,
we continue by going one level deeper (determining one more element of the
permutation). At the first disagreement, if the base colex has $\basischar$ and
the permuted colex has $\nonbasischar$, the permuted string is lexicographically
larger, so the permutation witnesses noncanonicity and we propagate the failing
position. If the base colex has $\nonbasischar$ and the permuted colex has
$\basischar$, it can never witness noncanonicity and we prune the DFS branch.

This DFS prunes the space of permutations with great efficiency, and,
furthermore, admits very nice properties on a more refined optimization level,
as one need not actually keep a partial inverse permutation, but an index of a
representative permutation that agrees with the partial permutation. In turn,
these indices can be iteratively calculated at each DFS node by calculating
offsets due to newly introduced inversions (similar to a Lehmer code). Each
DFS node then compares the permuted colex with the base colex on a block of
positions, and potentially issues forth its own descendants by performing some
trivial offset additions to the permutation index.

Every permutation $\sigma$ can be factored as $\rho \circ \tau$, where $\rho$
has the same ordered images as $\sigma$ on the first $r$ elements and maps
the remaining elements in increasing order, while $\tau$ fixes the first $r$
elements and permutes the remaining $n-r$. If $A_\pi$ denotes the action of a
permutation $\pi$ on colex indices, then $A_\sigma(j)=A_\rho(A_\tau(j))$. We
store the index maps for $\rho$ and $\tau$ separately and compose them during
the DFS, rather than storing a full action table for every $\sigma$. This
factorization reduces memory use and cache misses, and improves runtime.

\subsection{Matroid extensions - DFS over linear subclasses}
\label{sec:linear-subclasses}

The generation of candidate matroids is recursive and uses single-element
matroid extensions. As mentioned in \Cref{sec:preliminaries}, the
single-element extensions of a matroid can be obtained from its linear
subclasses, together with the extension by a coloop. The DFS search over linear
subclasses is adapted from the matroid extension module of SageMath~\cite{PZ25}.
Given a linear subclass, we translate it to a matroid extension, and, if it is
canonical, we output it.

In the extension DFS, the hyperplanes are ordered by the colex-smallest
independent $(r-1)$-subset $I$ they contain. Including a hyperplane $H$ in the
linear subclass changes $\basischar$ to $\nonbasischar$ at the positions of
the sets $I' \cup \{e\}$, for independent $(r-1)$-subsets $I' \subseteq H$, so
the first position $f_H$ that it changes is that of $I \cup \{e\}$. Distinct
hyperplanes have distinct such $I$, so $f_H$ is strictly increasing along
the ordering of the hyperplanes. At each step, the DFS branches on the first
free hyperplane $H$ and explores exclusion first, down to the leaf where all
remaining free hyperplanes are excluded. Suppose that the matroid extension
produced at that leaf has a colex string which fails canonicity at position
$j$, as witnessed by some permutation $\sigma$. Although the inclusion of $H$
may force the inclusion of additional free hyperplanes through linear-subclass
closure, these are later in the ordering, and so are all subsequent decisions.
In this case, the inclusion subtree of $H$ can be skipped whenever $j < f_H$.

\begin{lemma}
\label[lemma]{lem:prune}
    Let $X$ be a colex string, and let $\sigma$ be a permutation such that
    $\sigma(X)$ differs from $X$ for the first time at position $j$, with
    $X_j=\basischar$ and $\sigma(X)_j=\nonbasischar$ (so that $\sigma(X)>X$ and
    $X$ is noncanonical). Let $X'$ be obtained from $X$ by replacing
    $\basischar$ entries with $\nonbasischar$ entries at a set $K$ of positions,
    all greater than $j$. Then $\sigma(X')>X'$, so $X'$ is also noncanonical.
\end{lemma}
\begin{proof}
    At any position $i<j$, the strings $X$ and $\sigma(X)$ agree, and
    $X'_i=X_i$. If the permutation moves one of the changed entries into
    position $i$, then the entry of $\sigma(X)$ there was $\basischar$ and
    becomes $\nonbasischar$, while $X'_i=X_i=\basischar$. Thus, the first such
    disagreement makes $\sigma(X')$ lexicographically larger. Otherwise, the
    strings still agree at every $i<j$, while the original disagreement at
    position $j$ remains. In either case, $\sigma(X')$ is lexicographically
    larger than $X'$, so $X'$ is noncanonical.
\end{proof}

\begin{corollary}
    Suppose the DFS branch that excludes a free hyperplane $H$ has a
    noncanonical colex string $X$ at its all-excluded leaf, with witness
    permutation $\sigma$ and failing position $j$. If $j < f_H$, then every
    colex string in the inclusion subtree is noncanonical, and the whole subtree
    can be skipped.
\end{corollary}
\begin{proof}
    The inclusion subtree contains the strings obtained from $X$ by adding the
    zeros of $H$, of the hyperplanes forced by $H$, and of any later chosen
    hyperplanes. By the ordering, all these positions are at least $f_H > j$,
    and we can apply \Cref{lem:prune}.
\end{proof}

We also note that the so-called taboo flats introduced in~\cite{MMIB12} do not
provide a large speedup given the overall architecture of our algorithm. They do
however provide some speedup and we also include them, and slightly extend them.
We refer to~\cite{MMIB12,Mou26} for further details.

\subsection{Custom SZ compressor}

An issue that arises when generating a large number of matroids is the need
for a lot of storage space. To mitigate this issue we implement a simple
algorithm to compress the data, which works in an online fashion with negligible
overhead. The idea is the following: the colex encoding of each consecutive
matroid differs from the one of the previously generated matroid on very few
positions on average. For example, for $(r = 5, n = 10)$, the average number
of differing/flipped positions is around two. We exploit this fact by encoding
the matroid only by storing the flipped positions plus a sentinel separator
value. We compute the number of bytes required to store all values in $[0,
\binom{n}{r}]$, which correspond to the positions of a string of length
$\binom{n}{r}$ and the line length as the sentinel value. For $(r = 5, n = 10)$,
we need $\lceil \log_2(252 + 1) \rceil = 8$ bits, i.e., $1$ byte per block.

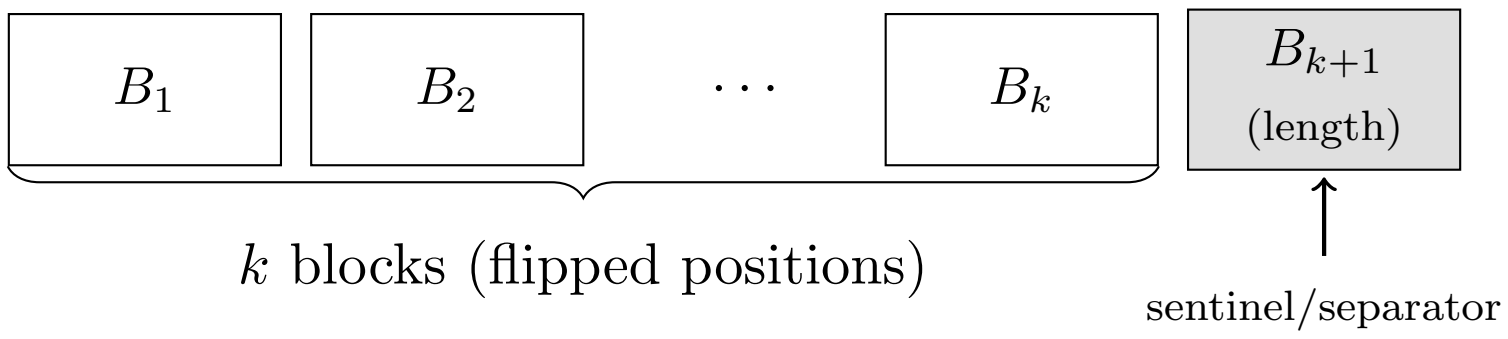
\begin{figure}[htbp]
\centering
\begin{tikzpicture}[
    block/.style={
        draw,
        minimum width=1.8cm,
        minimum height=1cm,
        align=center,
        font=\small
    },
    sentinel/.style={
        draw,
        minimum width=1.8cm,
        minimum height=1cm,
        align=center,
        font=\small,
        fill=gray!25
    }
]

% First B block
\node[block] (b1) at (0,0) {$B_1$};

% Second B block
\node[block] (b2) at (2.0,0) {$B_2$};

% Dots
\node at (4.0,0) {$\cdots$};

% N-th B block
\node[block] (bn) at (5.8,0) {$B_k$};

% Sentinel/length block
\node[sentinel] (bs) at (7.8,0) {$B_{k+1}$\\[2pt]\scriptsize(length)};

% Brace under the first n blocks
\draw[decorate, decoration={brace, amplitude=6pt, mirror}]
    (b1.south west) -- (bn.south east)
    node[midway, below=10pt] {$k$ blocks (flipped positions)};

% Arrow pointing to sentinel
\draw[->, thick] (7.8, -1.1) -- (7.8, -0.58)
    node[above] {};
\node[font=\scriptsize, align=center] at (7.8, -1.45) {sentinel/separator};

\end{tikzpicture}
\caption{Encoding of a matroid as a delta from the previous one: $k$
position-encoding data blocks $B_1, B_2, \ldots, B_k$, followed by a
sentinel/separator block $B_{k+1}$ storing the total length, i.e., the value
$\binom{n}{r}$.}
\label{fig:encoding}
\end{figure}

Because of the block-nature of this encoding, and the often-repeating values
(e.g., of the sentinel block), it can be recompressed using XZ with excellent
overall results. For example, for all $(5, 10)$-matroids, the storage required
after compression is $418.5\,\mathrm{GiB}$ (a naive text-file representation
would require about $739\,\mathrm{TiB}$). This translates to about $1.1$
bits per matroid\textemdash an impressively small value. We tested several
alternative encodings, but none gave a better practical trade-off than the
current SZ + XZ encoding. In particular, compressing the SZ output with bsc (a
block-sorting compressor) reduced the storage requirement by a factor of about
$1.5$ compared to XZ, but the requirements for decompression were impractical
for our use cases.

% ---------------------------------------------------------------
\section{Computing properties from parents}
% ---------------------------------------------------------------

Let $\Mlab{r}{n}$ denote all the labeled $(r, n)$-matroids, and let
$\Mcan{r}{n}$ denote the subset of canonical representatives, one from each
isomorphism class. Thus, $|\Mcan{r}{n}|=\M_{r,n}$.

The direct computation of various matroid properties, for the large collection
we have generated, can be very expensive. However, many invariants of interest
satisfy a deletion--contraction recurrence: their value on $M$ is determined
by the values on the two \emph{parents} $M \setminus e \in \Mlab{r}{n-1}$ and
$M / e \in \Mlab{r-1}{n-1}$, which live in much smaller already processed
universes. We describe a workflow that, after a one-time preprocessing,
computes such invariants for all canonical representatives in a single linear
pass, by quickly mapping a matroid to its parents, retrieving the parents'
precomputed properties, and determining the properties of interest from a
synthesis of the parents' properties.

Given the colex string of a canonical matroid $M \in \Mcan{r}{n}$ over $E = \{0,\ldots,n-1\}$, with
$e = n-1$ not a coloop:
\begin{itemize}
    \item $M \setminus e \in \Mcan{r}{n-1}$ is encoded in the
        $\binom{n-1}{r}$-prefix of the colex string;
    \item $M / e \in \Mlab{r-1}{n-1}$ is encoded in the
        $\binom{n-1}{r-1}$-suffix (not necessarily in canonical form).
\end{itemize}
If $e$ is a coloop then we only need $M / e$, and, for a canonical matroid, $e$
cannot be a loop.

The deletion parent is already canonical; its properties can therefore be looked
up directly from its colex string. The contraction suffix, however, need not be
canonical, so we first map it to the index of its canonical representative, and
look up its properties through that index.

To avoid random access and multiple reads of large files, we precompute the full
list of labeled $(r-1, n-1)$ contractions, sorted by colex string, each paired
with the canonical index of its isomorphism class. We then sort the canonical
$(r, n)$-matroids by their contraction suffix and scan the two sorted lists
together in a single merge-join. During the same scan, both parents' properties
are looked up and combined to obtain those of $M$. The one-time preprocessing
cost is that of producing and sorting $\Mlab{r-1}{n-1}$, and sorting
$\Mcan{r}{n}$ by suffix. After that, the cost is proportional to a sequential
read of the corresponding files.

Some examples of such invariants, loosely in increasing order of difficulty,
are:
\begin{itemize}
\item \emph{Readable from the colex string alone} (no parent data needed):
    colooplessness, sparse-pavingness, and the cogirth, which can be read
    off from the leading zeros of the encoding.
\item \emph{Boolean or numerical recursions in the two parents}:
    looplessness, simplicity, connectivity, pavingness, and the girth; for
    instance, for $e$ neither a loop nor a coloop, $M$ is connected if and
    only if at least one of $M \setminus e$ and $M / e$ is connected, and
    $\operatorname{girth}(M) = \min\{\operatorname{girth}(M \setminus e),\,
    \operatorname{girth}(M / e) + 1\}$.
\item \emph{The Tutte polynomial}:
    since storing the full polynomial for every matroid may be prohibitive, one
    may instead record specializations such as the M\"obius invariant, the beta
    invariant, or various statistics.
\item \emph{Minor-closed properties}:
    graphical, realizable (in general or over specified fields: e.g., binary or
    regular), or orientable: here the parents' data only give a fast rejection:
    if a parent fails the property, then so does $M$.
\end{itemize}

We conclude this section with a few enumeration results produced with the above
workflow.

\subsection{Property Enumeration Results}

We state the definitions of simple, connected, paving, and sparse paving
matroids, followed by links to their enumeration tables, which appear in
\Cref{app:property-tables}.

A matroid is \emph{simple} if it has no loops and no parallel elements, i.e.,
$r(\{e\}) = 1$ for all $e \in E$ and $r(\{e,f\}) = 2$ for all distinct $e, f \in
E$ (\Cref{tab:simple}).
It is \emph{connected} if every pair of distinct elements is contained in a
common circuit, i.e., for all distinct $e, f \in E$ there exists a circuit $C$
with $e, f \in C$ (\Cref{tab:connected}).
A matroid $M$ is \emph{paving} if every set of size $r(M) - 1$ is independent
(\Cref{tab:paving}).
It is \emph{sparse paving} if it does not have two dependent $r(M)$-sets whose
symmetric difference has size $2$ (\Cref{tab:sparse-paving}).

A canonical matroid is sparse paving if and only if its colex representation
does not begin with $\nonbasischar\nonbasischar$.
Sparse paving $(r, n)$-matroids are in bijection with independent sets of the
Johnson graph $J(n, r)$, as well as with $(n, 4, r)$ binary codes (codewords of
length $n$, minimum distance $4$, and Hamming weight $r$).

The value $2{,}630{,}337{,}889{,}305$ of sparse paving $(5, 10)$-matroids,
which appears in \Cref{tab:sparse-paving}, was first reported by \"Osterg\r{a}rd
(2010) in the context of $(10, 4, 5)$ binary codes, as noted in the lecture
notes of~\cite{Roy13}.

% ---------------------------------------------------------------
\section{Future Work}
% ---------------------------------------------------------------

A main future direction is the creation of a large richly annotated database
which will facilitate further research in matroid theory. The database will
extend beyond the basic properties included in the present work and will be
accessible through a high-quality interface. This project has attracted interest
from Christopher Eur and David Renshaw, who are working on it with support from
the Institute for Computer-Aided Reasoning in Mathematics (ICARM).
The generated matroids will serve as a basis for the workshop
\emph{Matroids and Computation} (ICARM, Pittsburgh, April 22--28, 2027,
\url{https://icarm.io/events/2027/matroids-and-computation/}), which aims to
explore large matroid datasets and to build the aforementioned database.

We also note that the enumeration of $\M_{3, 14}$ is likely within reach,
although we did not pursue it in this work. Further values do not appear
tractable with the current approach.

% ---------------------------------------------------------------
\section{AI Disclosure}
% ---------------------------------------------------------------

AI was used to translate the matroid extension module (the DFS search over
linear subclasses) of SageMath~\cite{PZ25} from Python to C++, and to create a
first implementation of the SZ compression scheme. Furthermore, AI helped the
author use performance analysis tools, as well as create the project's Makefile
and various utility scripts.
The model used was from the free tier of Claude, mostly during the first quarter
of 2026. All other work is the author's own.

% ---------------------------------------------------------------
\section{Acknowledgments}
% ---------------------------------------------------------------

We are very grateful to David Renshaw for orchestrating the large-scale
generation of the $(5, 10)$-matroids using Bridges-2 at Pittsburgh
Supercomputing Center (ACCESS allocation MTH260036), with support from ICARM
(NSF grant DMS 2425401).
We also thank Christopher Eur for helpful discussions.

% ---------------------------------------------------------------

\bigskip
\printamssignature
\clearpage

\appendix
\section{Property Enumeration Tables}
\label[appendix]{app:property-tables}

\begin{table}[htbp]
\vspace*{0.5cm}
\centering
\ttfamily
\small
\begin{tabular}{rrrrrrrrrrrrrrr}
\toprule
\diagbox[width=2em]{r}{n} & 0 & 1 & 2 & 3 & 4 & 5 & 6 & 7 & 8 & 9 & 10 & 11 &     12 &         13 \\
\midrule
0  & 1 & 0 & 0 & 0 & 0 & 0 &  0 &  0 &   0 &      0 &             0 &      0 &        0 &          0 \\
1  &   & 1 & 0 & 0 & 0 & 0 &  0 &  0 &   0 &      0 &             0 &      0 &        0 &          0 \\
2  &   &   & 1 & 1 & 1 & 1 &  1 &  1 &   1 &      1 &             1 &      1 &        1 &          1 \\
3  &   &   &   & 1 & 2 & 4 &  9 & 23 &  68 &    383 &          5249 & 232928 & 28872972 & 8764098352 \\
4  &   &   &   &   & 1 & 3 & 11 & 49 & 617 & 185981 &    4884573865 &     -- &       -- &         -- \\
5  &   &   &   &   &   & 1 &  4 & 22 & 217 & 188936 & 3222226143160 &     -- &       -- &         -- \\
6  &   &   &   &   &   &   &  1 &  5 &  40 &   1092 &    4886374072 &     -- &       -- &         -- \\
7  &   &   &   &   &   &   &    &  1 &   6 &     66 &          9742 &     -- &       -- &         -- \\
8  &   &   &   &   &   &   &    &    &   1 &      7 &           104 & 298034 &       -- &         -- \\
9  &   &   &   &   &   &   &    &    &     &      1 &             8 &    156 & 31898447 &         -- \\
10 &   &   &   &   &   &   &    &    &     &        &             1 &      9 &      229 & 9156391621 \\
11 &   &   &   &   &   &   &    &    &     &        &               &      1 &       10 &        326 \\
12 &   &   &   &   &   &   &    &    &     &        &               &        &        1 &         11 \\
13 &   &   &   &   &   &   &    &    &     &        &               &        &          &          1 \\
\bottomrule
\end{tabular}
\caption{Enumeration of simple matroids.}
\label{tab:simple}
\end{table}

\begin{table}[htbp]
\vspace*{1cm}
\centering
\ttfamily
\small
\begin{tabular}{rrrrrrrrrrrrrrr}
\toprule
\diagbox[width=2em]{r}{n} & 0 & 1 & 2 & 3 & 4 & 5 & 6 & 7 & 8 & 9 & 10 & 11 &     12 &         13 \\
\midrule
0  & 1 & 1 & 0 & 0 & 0 & 0 &  0 &  0 &   0 &      0 &             0 &      0 &        0 &          0 \\
1  &   & 1 & 1 & 1 & 1 & 1 &  1 &  1 &   1 &      1 &             1 &      1 &        1 &          1 \\
2  &   &   & 0 & 1 & 2 & 4 &  7 & 11 &  17 &     25 &            36 &     50 &       70 &         94 \\
3  &   &   &   & 0 & 1 & 4 & 15 & 52 & 187 &    901 &          8687 & 288341 & 31600478 & 9124493258 \\
4  &   &   &   &   & 0 & 1 &  7 & 52 & 731 & 188961 &    4886189447 &     -- &       -- &         -- \\
5  &   &   &   &   &   & 0 &  1 & 11 & 187 & 188961 & 3222227579025 &     -- &       -- &         -- \\
6  &   &   &   &   &   &   &  0 &  1 &  17 &    901 &    4886189447 &     -- &       -- &         -- \\
7  &   &   &   &   &   &   &    &  0 &   1 &     25 &          8687 &     -- &       -- &         -- \\
8  &   &   &   &   &   &   &    &    &   0 &      1 &            36 & 288341 &       -- &         -- \\
9  &   &   &   &   &   &   &    &    &     &      0 &             1 &     50 & 31600478 &         -- \\
10 &   &   &   &   &   &   &    &    &     &        &             0 &      1 &       70 & 9124493258 \\
11 &   &   &   &   &   &   &    &    &     &        &               &      0 &        1 &         94 \\
12 &   &   &   &   &   &   &    &    &     &        &               &        &        0 &          1 \\
13 &   &   &   &   &   &   &    &    &     &        &               &        &          &          0 \\
\bottomrule
\end{tabular}
\caption{Enumeration of connected matroids.}
\label{tab:connected}
\end{table}

\begin{table}[htbp]
\vspace*{1.51cm}
\centering
\ttfamily
\small
\begin{tabular}{rrrrrrrrrrrrrrr}
\toprule
\diagbox[width=2em]{r}{n} & 0 & 1 & 2 & 3 & 4 & 5 & 6 & 7 & 8 & 9 & 10 & 11 &     12 &        13 \\
\midrule
0  & 1 & 1 & 1 & 1 & 1 & 1 &  1 &  1 &   1 &      1 &             1 &      1 &        1 &          1 \\
1  &   & 1 & 2 & 3 & 4 & 5 &  6 &  7 &   8 &      9 &            10 &     11 &       12 &         13 \\
2  &   &   & 1 & 2 & 4 & 6 & 10 & 14 &  21 &     29 &            41 &     55 &       76 &        100 \\
3  &   &   &   & 1 & 2 & 4 &  9 & 23 &  68 &    383 &          5249 & 232928 & 28872972 & 8764098352 \\
4  &   &   &   &   & 1 & 2 &  5 & 18 & 322 & 147163 &    4528127436 &     -- &       -- &         -- \\
5  &   &   &   &   &   & 1 &  2 &  5 &  39 & 119050 & 2833036199763 &     -- &       -- &         -- \\
6  &   &   &   &   &   &   &  1 &  2 &   6 &    178 &    3189892025 &     -- &       -- &         -- \\
7  &   &   &   &   &   &   &    &  1 &   2 &      6 &          1714 &     -- &       -- &         -- \\
8  &   &   &   &   &   &   &    &    &   1 &      2 &             7 &  56625 &       -- &         -- \\
9  &   &   &   &   &   &   &    &    &     &      1 &             2 &      7 &  5003997 &         -- \\
10 &   &   &   &   &   &   &    &    &     &        &             1 &      2 &        8 & 1046034818 \\
11 &   &   &   &   &   &   &    &    &     &        &               &      1 &        2 &          8 \\
12 &   &   &   &   &   &   &    &    &     &        &               &        &        1 &          2 \\
13 &   &   &   &   &   &   &    &    &     &        &               &        &          &          1 \\
\bottomrule
\end{tabular}
\caption{Enumeration of paving matroids.}
\label{tab:paving}
\end{table}

\begin{table}[htbp]
\vspace*{1.555cm}
\centering
\ttfamily
\small
\begin{tabular}{rrrrrrrrrrrrrrr}
\toprule
\diagbox[width=2em]{r}{n} & 0 & 1 & 2 & 3 & 4 & 5 & 6 & 7 & 8 & 9 & 10 & 11 &     12 &         13 \\
\midrule
0  & 1 & 1 & 1 & 1 & 1 & 1 & 1 &  1 &   1 &      1 &             1 &     1 &       1 &          1 \\
1  &   & 1 & 2 & 2 & 2 & 2 & 2 &  2 &   2 &      2 &             2 &     2 &       2 &          2 \\
2  &   &   & 1 & 2 & 3 & 3 & 4 &  4 &   5 &      5 &             6 &     6 &       7 &          7 \\
3  &   &   &   & 1 & 2 & 3 & 6 & 14 &  32 &    163 &          1681 & 56461 & 5002315 & 1045978356 \\
4  &   &   &   &   & 1 & 2 & 4 & 14 & 270 & 113063 &    3150333226 &    -- &      -- &         -- \\
5  &   &   &   &   &   & 1 & 2 &  4 &  32 & 113063 & 2630337889305 &    -- &      -- &         -- \\
6  &   &   &   &   &   &   & 1 &  2 &   5 &    163 &    3150333226 &    -- &      -- &         -- \\
7  &   &   &   &   &   &   &   &  1 &   2 &      5 &          1681 &    -- &      -- &         -- \\
8  &   &   &   &   &   &   &   &    &   1 &      2 &             6 & 56461 &      -- &         -- \\
9  &   &   &   &   &   &   &   &    &     &      1 &             2 &     6 & 5002315 &         -- \\
10 &   &   &   &   &   &   &   &    &     &        &             1 &     2 &       7 & 1045978356 \\
11 &   &   &   &   &   &   &   &    &     &        &               &     1 &       2 &          7 \\
12 &   &   &   &   &   &   &   &    &     &        &               &       &       1 &          2 \\
13 &   &   &   &   &   &   &   &    &     &        &               &       &         &          1 \\
\bottomrule
\end{tabular}
\caption{Enumeration of sparse paving matroids.}
\label{tab:sparse-paving}
\end{table}

\end{document}